\documentclass[10pt,a4paper]{article}
\usepackage[T1]{fontenc}
\usepackage[utf8]{inputenc}
\usepackage{lmodern}
\usepackage[a4paper,margin=27mm]{geometry}
\usepackage{amsmath,amssymb,amsthm,mathtools}
\usepackage{microtype,booktabs,array,longtable}
\usepackage{xcolor}
\usepackage[colorlinks=true,linkcolor=blue!45!black,citecolor=blue!45!black,urlcolor=blue!45!black]{hyperref}
\usepackage{enumitem}
\usepackage{stackrel}
\usepackage{eucal}
\hypersetup{pdftitle={The square is the optimal Dirac rectangle},pdfauthor={David Krejcirik, Vladimir Lotoreichik, Rossano Sannipoli},pdfsubject={Spectral optimisation of Dirac rectangles}}
\numberwithin{equation}{section}
\newtheorem{theorem}{Theorem}[section]
\newtheorem{proposition}[theorem]{Proposition}
\newtheorem{lemma}[theorem]{Lemma}

\theoremstyle{remark}

\newcommand{\C}{\mathbb C}
\newcommand{\R}{\mathbb R}

\newcommand{\Dom}{\mathsf D}
\newcommand{\ademi}{\mbox{$\frac{a}{2}$}}
\newcommand{\bdemi}{\mbox{$\frac{b}{2}$}}
\newcommand{\demi}{\mbox{$\frac{1}{2}$}}
\newcommand{\obal}{\mathop{\mathrm{span}}\nolimits}
\newcommand{\der}{\mathrm{d}}
\newcommand{\ie}{\emph{i.e.}}

\newcommand{\cf}{\emph{cf.}}
\begin{document}
%
\title{\textbf{The square is the optimal Dirac rectangle}}
\author{David Krej\v{c}i\v{r}\'{i}k, 
Vladimir Lotoreichik and Rossano Sannipoli}
\date{\small 
\emph{
\begin{quote}
\begin{center}
Department of Mathematics, Faculty of Nuclear Sciences and 
Physical Engineering, Czech Technical University in Prague, 
Trojanova 13, 12000 Prague 2, Czech Republic;
david.krejcirik@fjfi.cvut.cz, 
vladimir.lotoreichik@fjfi.cvut.cz,
rossano.sannipoli@fjfi.cvut.cz
\end{center}
\end{quote}
}
\smallskip
14 December 2026}
\maketitle
%
\begin{abstract}
\noindent
It is shown that the lowest positive eigenvalue of 
the Dirac operator on rectangles is minimised by the square,
under either the area or the perimeter constraint.
This affirmatively resolves conjectures formulated 
in \cite{BrietKrejcirik2022} five years ago.
\end{abstract}

\section{Introduction}
Designing optimal shapes has attracted humankind from early ages
and has led to challenging mathematical problems.
Leaving aside the notorious optimality of the ball,
in this paper we focus on the illusively simple case of rectangles
$$
  \Omega_{a,b} := (-\ademi,\ademi) \times (-\bdemi,\bdemi)
  \qquad \mbox{with} \qquad
  a,b >0
  \,.
$$
Is the optimal rectangle a square?

Due to the explicit knowledge of the area and perimeter,
it is well known that the square has the largest area 
(respectively, the smallest perimeter)
among all rectangles of fixed perimeter 
(respectively, fixed area).
This ``discrete'' version of the classical isoperimetric problem
was known to the ancient Greeks before Christ. 

Passing from geometry to physics, 
let us consider the boundary value problem
\begin{equation}\label{Dirichlet} 
\left\{
\begin{aligned}
  -\Delta u &= \Lambda u
  && \mbox{in} && \Omega_{a,b} 
  \,,
  \\
  u &= 0 
  && \mbox{on} && \partial\Omega_{a,b} 
  \,.
\end{aligned}
\right.
\end{equation}
Again, due to the explicit knowledge of the solutions
by separation of variables, it is true that the lowest 
eigenvalue~$\Lambda_1$ is minimised by the square, 
under either the area or the perimeter constraint.
This spectral optimality of the square follows from Euler's
computation in the 18th century~\cite{Euler_1766}.
The classical interpretation of the result is that
the square produces the lowest fundamental tone 
among all rectangular drums of fixed membrane area or perimeter.
In quantum mechanics, the ground-state energy 
of a non-relativistic particle constrained 
to a rectangular nanostructure is minimised by the square. 

The situation changes drastically if the Laplacian 
in~\eqref{Dirichlet} is replaced by an operator 
for which the separation of variables does not work. 
An example is the bi-Laplacian,
subject to Dirichlet boundary conditions (clamped plate problem),
for which the optimality of the square 
remains a mystery~\cite{Buoso-Freitas_2020}.
Another example is the Dirichlet Laplacian,
subject to homogeneous magnetic fields~\cite{K14}.
Because of the lack of explicit solutions 
and symmetrisation techniques, 
the optimality of the square in these circumstances 
constitutes a challenging open problem in spectral geometry,
despite the apparent simplicity of the geometry.

The purpose of this paper is to establish 
the optimality of the square in yet another example 
of an operator for which the eigenvalue problem 
does not admit separation of variables 
(nor are any symmetrisation techniques 
available)~\cite{BrietKrejcirik2022}:
the Dirac operator
\begin{equation}\label{Dirac} 
\left\{
\begin{aligned}
  \begin{pmatrix}
    m & -i (\partial_1-i\partial_2) \\
    -i(\partial_1+i\partial_2) & -m
  \end{pmatrix}
  \begin{pmatrix}
    u_1 \\ u_2
  \end{pmatrix}
  &= \lambda 
   \begin{pmatrix}
    u_1 \\ u_2
  \end{pmatrix}
  && \mbox{in} \quad \Omega_{a,b} 
  \,,
  \\
  u_2 &= \mp u_1 
  && \mbox{on} \quad \left(-\ademi,\ademi\right) \times \left\{\pm \bdemi\right\} \,,
  \\
  u_2 &= \pm iu_1 
  && \mbox{on} \quad \left\{\pm \ademi\right\} \times \left(-\bdemi,\bdemi\right)  
  \,,
\end{aligned}  
\right.
\end{equation}
where~$m$ is a non-negative parameter. 
In quantum mechanics, the spectrum of~\eqref{Dirac}
represents energies of a relativistic particle of mass~$m$
constrained to~$\Omega_{a,b}$. 
The boundary conditions of~\eqref{Dirac}
(called MIT or infinite-mass)
are a relativistic analogue of Dirichlet conditions 
and naturally arise in mathematical models of 
graphene nanostructures.
It is known that the spectrum of~\eqref{Dirac} is purely discrete,
with positive and negative eigenvalues accumulating at~$\pm\infty$. 
Let $\lambda_1(a,b)$ denote the lowest positive eigenvalue.
Our main result shows that the square is optimal,
under either the area or the perimeter constraint.

\begin{theorem}\label{thm:main}
For every $m\geq0$ and every $a,b>0$, it holds
\begin{equation}\label{both}
\lambda_1(a,b)
\geq
\lambda_1\big(\mbox{$\sqrt{ab},\sqrt{ab}$}\big)
\geq
\lambda_1\big(\mbox{$\frac{a+b}{2},\frac{a+b}{2}$}\big).
\end{equation}
In both inequalities,
equality holds if and only if $a=b$.
\end{theorem}

The optimality of the square among rectangles 
was originally conjectured in~\cite{BrietKrejcirik2022} 
and later numerically supported in~\cite{AntunesBentoKrejcirik2024}
(along with further conjectures about higher eigenvalues).
The present paper therefore affirmatively resolves 
both the isochoric and isoperimetric conjectures
in this ``discrete'' setting. 
More specifically, the optimality of the square
under the area constraint is the first inequality in~\eqref{both},
while the optimality under the perimeter constraint
follows from this crucial result 
and the relatively elementary second inequality in~\eqref{both}.   
It is worth noting that the isochoric optimality of the disk 
among all simply connected domains in the Dirac setting
has been announced only recently~\cite{AmmariQiu2026},
following decade-long attempts of several research groups  
\cite{BenguriaFournaisStockmeyerVanDenBosch2017SpectralGaps,
LotoreichikOurmieresBonafos2019,
AntunesBenguriaLotoreichikOurmieresBonafos2021,
Behrndt-Frymark-Holzmann-Stelzer-Landauer_2024,
DuranMasSanzPerela2026,
Duran2026EigenvalueBounds}
to prove it.

Following~\cite{BrietKrejcirik2022}, 
our proof of Theorem~\ref{thm:main} relies 
on a variational formulation for the square of the eigenvalue.
This enabled the authors of~\cite{BrietKrejcirik2022}
to derive upper and lower bounds, which imply
the optimality of the square in the regime of large masses
or high-aspect-ratio rectangles.
At the same time, a robust approach based on symmetries of rectangles 
and a nonlinear variational problem was suggested 
in~\cite{BrietKrejcirik2022}
to tackle the conjectures in their full generality.
 
In the present paper, we do not exploit 
the nonlinear reformulation of~\cite{BrietKrejcirik2022}.
However, we do heavily employ 
the symmetries, which enable us to suitably decompose
the underlying spinorial Hilbert space. 
In this way, we manage to reduce the proof of Theorem~\ref{thm:main} 
to establishing an \emph{upper} bound to the eigenvalue in the square
(Proposition~\ref{prop:criterion}).
The latter is then achieved by a scalar upper-bound criterion
(Proposition~\ref{lem:scalar-trial}),
which might be of independent interest,
and an explicit quartic-polynomial trial function. 
We hope that the chain of new ideas that we develop 
in this paper will be useful to tackle the spectral optimality 
of the square for the other operators without separation of variables. 

The organisation of this paper is as follows. 
In Section~\ref{Sec.pre}, in addition to recalling 
the variational formulation of $\lambda_1(a,b)$ 
and symmetries of the Dirac operator on rectangles, 
we introduce a suitable parameterisation of isochoric rectangles,
develop the symmetry-based decomposition of the Hilbert space
and derive bounds to the (relativistic) Dirac operator
in terms of (non-relativistic) Robin Laplacians.
The cornerstone of this paper is Section~\ref{Sec.sufficient},
where we establish the crucial Proposition~\ref{prop:criterion}
on which our proof of Theorem~\ref{thm:main} is based.
To apply it, in Section~\ref{Sec.scalar}, 
we prove Proposition~\ref{lem:scalar-trial}
and construct a suitable trial function. 
The paper is concluded by Section~\ref{Sec.proof},
where we complete the proof of the isochoric result 
of Theorem~\ref{thm:main} and establish the isoperimetric 
result as a consequence by scaling.

\section{Preliminaries}\label{Sec.pre}
\subsection{The variational formulation}
Following~\cite{BrietKrejcirik2022}, 
we understand the boundary value problem~\eqref{Dirac}
as the spectral problem for the Dirac operator~$H_{a,b}$
in the Hilbert space $L^2(\Omega_{a,b};\C^2)$,
whose vector-valued elements 
$ 
  u
  = 
  \begin{psmallmatrix}
  u_1 \\ u_2 
  \end{psmallmatrix}
$  
are called spinors.
More specifically, $H_{a,b}$ acts as the matrix-valued operator
in~\eqref{Dirac} and its domain $\Dom(H_{a,b})$ 
consists of spinors
$
  u \in W^{1,2}(\Omega_{a,b};\C^2)
$ 
satisfying 
the boundary conditions of~\eqref{Dirac} in the sense of traces.
The operator~$H_{a,b}$ is self-adjoint 
\cite{LeTreustOurmieresBonafos2018,Pankrashkin_2026,
Duran-Pankrashkin}
and has a compact resolvent. 
Moreover, its eigenvalues lie in $(-\infty,-m)\cup(m,\infty)$
and are symmetrically distributed with respect to the origin.

As in~\cite{BrietKrejcirik2022}, 
it will be useful to work in a Hilbert space independent of~$a,b$.
This is achieved by the unitary transform
$
  U: L^2(\Omega_{a,b};\C^2)
  \to L^2(\Omega_{1,1};\C^2)
$
by setting $(Uu)(x):=\sqrt{ab} \, u(ax_1,bx_2)$.
Define a unitarily equivalent (therefore isospectral) 
operator $\hat{H}_{a,b} := U H_{a,b} U^{-1}$.
Clearly, $\hat{H}_{1,1} = H_{1,1}$.
Moreover, $\Dom(\hat{H}_{a,b})=\Dom(\hat{H}_{1,1})$ for every $a,b>0$,
so we actually have 
$$
  \Dom(\hat{H}_{a,b}) = \Dom(H_{1,1}) 
  =: \mathcal{D}
  \,.
$$
We also write $\Omega_0 := \Omega_{1,1}$ for the unit square.
With an abuse of notation, 
we keep the notation~$u$ 
for the elements of $L^2(\Omega_0;\C^2)$. 

In summary, we have the variational characterisation
\begin{equation}\label{Rayleigh}  
  \lambda_1(a,b)^2 
  = \inf_{u \in \mathcal{D}\setminus\{0\}} 
  \frac{\|\hat{H}_{a,b} u\|^2}{\|u\|^2}  
  \,,
\end{equation}
where the infimum is attained at an eigenfunction of~$\hat{H}_{a,b}^2$.
An integration by parts yields the useful formula
\begin{equation}\label{hat} 
  \hat{h}_{a,b}[u] :=
  \|\hat{H}_{a,b} u\|^2 =
  \frac{1}{a^2} \, \|\partial_1 u\|^2 
  + \frac{1}{b^2} \, \|\partial_2 u\|^2
  + m^2 \|u\|^2 
  + \frac{m}{a} \, \|\gamma_\parallel u\|^2
  + \frac{m}{b} \, \|\gamma_= u\|^2
  \,,
\end{equation}
where 
$
  \gamma_=: 
  W^{1,2}(\Omega_0;\C^2) \to L^2(\partial_=\Omega_0;\C^2)
$ 
and 
$
  \gamma_\parallel:
  W^{1,2}(\Omega_0;\C^2) \to L^2(\partial_\parallel\Omega_0;\C^2)
$
stand for the trace operator on 
the horizontal and vertical boundaries
\begin{equation*} 
\begin{aligned}
  \partial_=\Omega_0
  &:= \left[\left(-\demi,\demi\right) \times \left\{-\demi\right\}\right] 
  \cup 
  \left[\left(-\demi,\demi\right) \times \left\{\demi\right\}\right]
  \,,
  \\ 
  \partial_\parallel\Omega_0
  &:= \left[\left\{-\demi\right\} \times \left(-\demi,\demi\right)\right]
  \cup
  \left[\left\{\demi\right\} \times \left(-\demi,\demi\right)\right] 
  \,.
\end{aligned}  
\end{equation*}
(Using the same symbol~$\|\cdot\|$ for the different norms
should not cause any confusion, because the topology is 
determined by the space in which the respective function lies.)

The sesquilinear form associated with the quadratic form
$u \mapsto \hat{h}_{a,b}[u]$ 
with domain $\Dom(\hat{h}_{a,b}) := \mathcal{D}$
is denoted 
by $(u,v) \mapsto \hat{h}_{a,b}(u,v)$
and it is assumed to be linear in the second argument.  
Removing the irrelevant constant term in~\eqref{hat},
we are rather interested in the shifted form
$$
  q_{a,b}[u] := \hat{h}_{a,b}[u] - m^2 \, \|u\|^2 
  \,, \qquad
  \Dom(q_{a,b}) := \mathcal{D}
  \,.
$$ 
Correspondingly, we introduce $E_{a,b}(m) := \lambda_1(a,b)^2 - m^2$,
where $\lambda_1(a,b)$ is also $m$-dependent.

\subsection{Symmetries}
Since we are primarily interested in the isochoric constraint
(the isoperimetric result then follows as a consequence),
we shall assume that the product~$ab$ is constant, say~$1$ 
(without loss of generality, for the mass parameter $m \geq 0$
is kept arbitrary).
It turns out that a useful parameterisation reads
\begin{equation}\label{parameterisation}
  a_t := e^t 
  \qquad\mbox{and}\qquad  
  b_t := e^{-t}
  \,,
\end{equation}
where $t \in \R$.
Of course, it is enough to restrict to non-negative~$t$,
with $t=0$ corresponding to the unit square~$\Omega_0$.  
With the parameterisation~\eqref{parameterisation},
we set $\Omega_t := \Omega_{a_t,b_t}$,
$q_t := q_{a_t,b_t}$ and $E_t(m) := E_{a_t,b_t}(m)$.

Our proof strategy is related to the decomposition
\begin{equation}\label{decomposition} 
  q_t = q_t^+ + q_t^-
\end{equation}
with
$$
\begin{aligned}
  q_t^+[u] &:= \cosh(2t) \,
  \big(\|\partial_1 u\|^2 + \|\partial_2 u\|^2\big) 
  + m \, \cosh(t) \, \big(\|\gamma_\parallel u\|^2 + \|\gamma_= u\|^2\big)
  \,,
  \\
  q_t^-[u] &:= \sinh(2t) \,
  \big(\|\partial_2 u\|^2 - \|\partial_1 u\|^2\big) 
  + m \, \sinh(t) \, \big(\|\gamma_= u\|^2 - \|\gamma_\parallel u\|^2\big)
  \,.
\end{aligned}  
$$
The idea is that~$q_t^+$ is invariant under the quarter-turn,
while~$q_t^-$ changes sign.   
More specifically, following~\cite{BrietKrejcirik2022},
we introduce the unitary transform~$R$ on $L^2(\Omega_0;\C^2)$ by
\begin{equation}\label{rotation}
  (Ru)(x_1,x_2) := 
  \begin{pmatrix}
     i u_1(-x_2,x_1) \\
     u_2(-x_2,x_1) 
  \end{pmatrix}  
  \,,
\end{equation}
which can be interpreted as a rotation by $90$ degrees.
Note that $R^4=I$ and $R\mathcal{D}=\mathcal{D}$.
Then $q_t^\pm[Ru] = \pm q_t^\pm[u]$
for every $u \in \mathcal{D}$,
which can be easily verified by a change of variables
in the corresponding integrals.
Consequently, $q_t[Ru]=q_{-t}[u]$,
which implies $E_{-t}(m) = E_t(m)$ due to~\eqref{Rayleigh}.

It was noted already in~\cite{BrietKrejcirik2022} that
$\sigma(R) = \{\pm 1, \pm i\}$.
The novelty of the present paper is to employ 
the invariant subspaces
$$
  \mathcal{D}_{(\alpha)} := \{u \in \mathcal{D}: \ Ru=\alpha u\}
$$
with $\alpha \in \sigma(R)$.
It follows that 
$
\mathcal{D} =
\mathcal{D}_{(1)} \oplus \mathcal{D}_{(-1)}
\oplus \mathcal{D}_{(i)} \oplus \mathcal{D}_{(-i)}
$.
More specifically, given any $u \in \mathcal{D}$, one has
$$
  u = 
  \sum_{\alpha \in \sigma(R)} u_{(\alpha)} 
  \qquad \mbox{with} \qquad
  u_{(\alpha)} := 
  \frac{1}{4} 
  \sum_{j=0}^3 \alpha^{-j} R^j u
  \in \mathcal{D}_{(\alpha)}
  \,.
$$
The following lemma asserts that~$q_t$ 
is an orthogonal sum of its restrictions to 
$\mathcal{D}_{(1)} \oplus \mathcal{D}_{(-1)}$
and $\mathcal{D}_{(i)} \oplus \mathcal{D}_{(-i)}$.

\begin{lemma}\label{lem:rotation}
For every $u \in \mathcal{D}$, one has
$$
  q_t[u] = q_t[u_{(1)} + u_{(-1)}]
  + q_t[u_{(i)} + u_{(-i)}]
  \,.
$$
\end{lemma}
\begin{proof}
Recall that $q_t^\pm(Ru,Rv) = \pm q_t^\pm(u,v)$
for every $u,v \in \mathcal{D}$.
Given any $\alpha,\beta\in \sigma(R)$, 
let us suppose that $Ru=\alpha u$ and $Rv=\beta v$. 
Then 
\begin{equation*}
\overline\alpha\beta\,q_t^\pm(u,v) 
= q_t^\pm(Ru,Rv) = \pm q_t^\pm(u,v)
  \,.
\end{equation*}
Consequently, $q_t^+(u,v)$ (respectively, $q_t^-(u,v)$) is non-zero
only if $\overline\alpha\beta=1$ 
(respectively, $\overline\alpha\beta=-1$), that is, only if 
$\beta=\alpha$ (respectively, $\beta=-\alpha$).
Given now $u \in \mathcal{D}_{(1)} \oplus \mathcal{D}_{(-1)}$
and $v \in \mathcal{D}_{(i)} \oplus \mathcal{D}_{(-i)}$,
it follows that 
$$
  q_t[u+v] = q_t[u] + q_t[v] + 2 \, \Re q_t(u,v)
  = q_t[u] + q_t[v] 
  \,,
$$
which concludes the proof of the lemma.
\end{proof}

\subsection{Dirichlet--Robin eigenvalues}
In this and the following subsections, 
we derive bounds to the (relativistic) Dirac operator~$H_{1,1}$
in terms of (non-relativistic) Robin Laplacians.
Because of the rectangular geometry
(and the separation of variables in the non-relativistic setting), 
it is enough to consider the latter in the one-dimensional interval
$I:=(-\demi,\demi)$.

Given any non-negative number~$s$,
let $\nu(s)^2$ denote the lowest eigenvalue of 
the Dirichlet--Robin problem
\begin{equation}\label{Dirichlet-Robin}
\left\{
\begin{aligned}
  -f'' &= \nu^2 f && \mbox{in} \ I \,, \\
   f(-\demi) &= 0 \,, \\
   f'(\demi) + s \, f(\demi) &=0 
   \,.
\end{aligned}  
\right.
\end{equation}
The notation~$\nu$ is consistent with that 
of~\cite[Sec.~III]{BrietKrejcirik2022},
where $\sqrt{m^2 + \nu(m)^2}$ coincides with the lowest positive 
eigenvalue of the one-dimensional $m$-mass Dirac operator on~$I$,
subject to infinite-mass boundary conditions. 
The square root $\nu(s)\in [\frac{\pi}{2},\pi)$ 
is the unique solution of
\begin{equation}\label{implicit-DR}
-\nu\cot(\nu)=s \,;
\end{equation}
in particular, $\nu(0)= \frac{\pi}{2}$.
The variational characterisation of~$\nu(s)^2$ reads
\begin{equation}\label{eq:DRvarcar}
\nu(s)^2=
\inf_{\stackrel[f(-\frac12)=0]{}{f\in W^{1,2}(I)\setminus\{0\}}}
\frac{\|f'\|^2+s \, |f(\frac12)|^2}
{\|f\|^2} \,,
\end{equation}
where the norm~$\|\cdot\|$ is that of~$L^2(I)$.
The same number is achieved if the boundary conditions are reversed.
The variational characterisation 
implies the following estimates in the square~$\Omega_0$
(the same idea is used in \cite[Sec.~V]{BrietKrejcirik2022}
to prove the lower bound of Thm.~1 there).

\begin{lemma}\label{lem:direction}
For every $s\geq0$ and $u\in\mathcal{D}$, 
one has
\begin{equation}\label{eq:direction}
\begin{aligned}
\|\partial_1u\|^2+s \, \|\gamma_{\parallel}u\|^2
&\geq\nu(s)^2 \, \|u\|^2 \,,\\
\|\partial_2u\|^2+s \, \|\gamma_{=}u\|^2
&\geq\nu(s)^2 \, \|u\|^2 \,.
\end{aligned}
\end{equation}
\end{lemma}
\begin{proof}
The infinite-mass boundary conditions of~$\mathcal{D}$ read  
(\cf~\eqref{Dirac})
\begin{equation}\label{eq:boundcondsides}
\begin{aligned}
u_1(x_1,-\tfrac12)-u_2(x_1,-\tfrac12)&=0 \,,
&&& u_1(-\tfrac12,x_2)- i u_2(-\tfrac12,x_2)&=0 \,,
\\
u_1(x_1,\tfrac12)+u_2(x_1,\tfrac12)&=0 \,,
&&& u_1(\tfrac12,x_2)+ i u_2(\tfrac12,x_2)&=0 \,,
\end{aligned}
\end{equation}
for almost every $x_1,x_2 \in I$.
For the vertical (respectively, horizontal) boundaries,
these conditions say 
$
  u(\tfrac12,x_2)\in
  \obal\{ \begin{psmallmatrix} 1 \\i \end{psmallmatrix} \}
$ 
and
$
  u(-\tfrac12,x_2)\in
  \obal\{ \begin{psmallmatrix} 1 \\ -i \end{psmallmatrix} \}
$
(respectively, 
$
  u(x_1,\tfrac12)\in
  \obal\{ \begin{psmallmatrix} 1 \\ -1 \end{psmallmatrix} \}
$ 
and
$
  u(x_1,-\tfrac12)\in
  \obal\{ \begin{psmallmatrix} 1 \\ 1 \end{psmallmatrix} \}
$). 
Using the orthonormal basis
$
  e_+ := \frac{1}{\sqrt{2}} 
  \begin{psmallmatrix} 1 \\i \end{psmallmatrix}
$,
$
  e_- := \frac{1}{\sqrt{2}} 
  \begin{psmallmatrix} 1 \\ -i \end{psmallmatrix}
$
(respectively,
$
  e_+ := \frac{1}{\sqrt{2}} 
  \begin{psmallmatrix} 1 \\ 1 \end{psmallmatrix}
$,
$
  e_- := \frac{1}{\sqrt{2}} 
  \begin{psmallmatrix} 1 \\ -1 \end{psmallmatrix}
$), 
there exist functions $f_\pm \in W^{1,2}(\Omega_0)$
satisfying (in both cases)
\begin{equation*}
u(x)=f_+(x) \, e_++f_-(x) \, e_- \,.
\end{equation*}
The boundary conditions imply $f_\pm(\mp\tfrac12,x_2)=0$ 
(respectively, $f_\pm(x_1,\pm\tfrac12)=0$).
Applying the variational characterisation of~$\nu^2$
to the functions $x_1 \mapsto f_\pm(x_1,x_2)$ 
(respectively, $x_2 \mapsto f_\pm(x_1,x_2)$),
we obtain 
\begin{equation*}
\begin{aligned}
\int_I\bigl(|\partial_1f_+(x)|^2+|\partial_1f_-(x)|^2\bigr)\,\der x_1
+s \, \bigl(|f_+(\tfrac12,x_2)|^2+|f_-(-\tfrac12,x_2)|^2\bigr) 
&\geq\nu(s)^2\!\int_I\bigl(|f_+(x)|^2+|f_-(x)|^2\bigr)\,\der x_1 ,
\\
\int_I\bigl(|\partial_2f_+(x)|^2+|\partial_2f_-(x)|^2\bigr)\,\der x_2
+s \, \bigl(|f_+(x_1,-\tfrac12)|^2+|f_-(x_1,\tfrac12)|^2\bigr) 
&\geq\nu(s)^2\!\int_I\bigl(|f_+(x)|^2+|f_-(x)|^2\bigr)\,\der x_2 ,
\end{aligned}
\end{equation*}
for almost every $x_2\in I$ (respectively, $x_1 \in I$).
Integrating over~$x_2$ (respectively, $x_1$) in~$I$,
we arrive at~\eqref{eq:direction}.   
\end{proof}

For later purposes, we also derive 
the following explicit lower bound,
which is an alternative to \cite[Eq.~(10)]{BrietKrejcirik2022}.
Note that the bound is sharp for both $s=0$ and $s \to \infty$.
\begin{lemma}\label{Lem.Poincare}
\label{lem:robin-lower}
For every $s\geq0$, one has
$$
  \nu(s)^2 \geq \frac{\pi^2}{4} \,
  \frac{32s+3\pi^2}{8s+3\pi^2} 
  \,.
$$
\end{lemma}
\begin{proof}
Let $\varphi(x):=\sqrt2 \, \sin\big(\frac{\pi}{2}(x+\demi)\big)$,
the first normalised eigenfunction of the Dirichlet--Neumann problem in~$I$
(\ie, for $s=0$ in~\eqref{Dirichlet-Robin}).
Then $\|\varphi'\|^2=\frac{\pi^2}{4}$.
Given any $f \in W^{1,2}(I)$ with $f(-\demi) = 0$, let us set 
$$
  g := f - \alpha \, \varphi 
  \ \in W_0^{1,2}(I)
  \,, \qquad \mbox{where} \qquad
  \alpha := \frac{f(\demi)}{\sqrt2}
  \,.
$$
An integration by parts gives 
$\langle \varphi',g' \rangle = \frac{\pi^2}{4} \langle \varphi,g \rangle$.
At the same time,
\begin{equation}\label{Poincare}
  \|f'\|^2 - \mbox{$\frac{\pi^2}{4}$} \|f\|^2
  = \|g'\|^2 - \mbox{$\frac{\pi^2}{4}$} \|g\|^2
  \geq (\pi^2-\mbox{$\frac{\pi^2}{4}$}) \|g\|^2
  = \mbox{$\frac{3\pi^2}{4}$} \|g\|^2
  \,,
\end{equation}
where the inequality follows by the Dirichlet 
Poincar\'e inequality in~$I$.
For any non-negative $A,B$ and positive~$c$, 
one has the identity
\begin{equation*}
c A^2+s B^2-
\frac{c s}{c+s}(A+B)^2
=\frac{(c A-sB)^2}{c+s}\geq0
\,.
\end{equation*}
Taking $A:=\|g\|$ and $B:=|\alpha|$, 
we arrive at
\begin{equation}\label{Poincare2}
c \, \|g\|^2 
+ \mbox{$\frac{s}{2}$} \, |f(\demi)|^2
\geq\frac{c s}{c+s}
\big(\|g\|+|\alpha|\big)^2
\geq\frac{c s}{c+s}\|f\|^2,
\end{equation}
where the last inequality follows from
$
  \|f\|\leq\|g\|+|\alpha|\|\varphi\|=\|g\|+|\alpha|
$.
Taking $c:= \frac{3\pi^2}{4}$ in~\eqref{Poincare2}
and combining the inequality with~\eqref{Poincare},
the variational characterisation~\eqref{eq:DRvarcar} yields
\begin{equation*}
\nu(\mbox{$\frac{s}{2}$})^2\geq
\frac{\pi^2}{4}
+\frac{3\pi^2 s}{3\pi^2+4s}
= \frac{\pi^2}{4} \,
  \frac{16s+3\pi^2}{4s+3\pi^2} 
\,.
\end{equation*}
This is equivalent to the announced result.
\end{proof}

\subsection{Robin--Robin eigenvalues}
Now consider the Robin problem
\begin{equation}\label{Robin-Robin}
\left\{
\begin{aligned}
  -\varphi'' &= \rho \, \varphi && \mbox{in} \ I \,, \\
   \pm \varphi'(\pm \demi) + m \, \varphi(\pm \demi) &=0 
   \,.
\end{aligned}  
\right.
\end{equation}
The lowest eigenvalue $\rho_1(m) \in [0,\pi^2)$ is the unique solution of
\begin{equation}\label{implicit-RR1}
  \sqrt{\rho} \, \tan\big(\demi\sqrt{\rho}\big)=m \,; 
\end{equation}
in particular, $\rho_1(0)=0$ is the lowest Neumann eigenvalue of~$I$.
The second eigenvalue $\rho_2(m) \in [\pi^2,(2\pi)^2)$ 
is the unique solution of
\begin{equation}\label{implicit-RR2}
  -\sqrt{\rho} \, \cot\big(\demi\sqrt{\rho}\big)=m \,;
\end{equation}
in particular, $\rho_2(0)=\pi^2$ is the second Neumann eigenvalue of~$I$.
Comparing the implicit equations~\eqref{implicit-DR}
and~\eqref{implicit-RR2} 
(or using that the second eigenfunction~$\varphi_2$ is odd), 
$\rho_2(m)$ coincides with the lowest Dirichlet--Robin 
eigenvalue in $(0,\demi)$, namely, 
\begin{equation}\label{eq:lambda2I}
  \rho_2(m) = 4 \, \nu(\mbox{$\frac{m}{2}$})^2.
\end{equation}

Consider now the Robin problem on the square 
\begin{equation}\label{R-square}
\left\{
\begin{aligned}
-\Delta \phi &=\Lambda \, \phi
&& \text{in} \quad \Omega_0 \,,\\
\frac{\partial \phi}{\partial n} +m \phi &=0 
&& \text{on} \quad \partial \Omega_0 \,,
\end{aligned}
\right.
\end{equation}
where~$n$ denotes the outward unit normal of~$\Omega_0$.
Since $\Omega_0 = I^2$ 
(and the Robin Laplacian admits a separation of variables),
its eigenvalues (respectively, eigenfunctions) 
are sums (respectively, products)  
of the one-dimensional eigenvalues (respectively, eigenfunctions) in~$I$. 
In particular, the lowest eigenvalue of~\eqref{R-square} reads
$\Lambda_1(m) = 2 \, \rho_1(m)$ and corresponds to the eigenfunction 
$\phi_1(x) := \varphi_1(x_1) \varphi_1(x_2)$,
where~$\varphi_1$ is the first eigenfunction of~\eqref{Robin-Robin}.
The second eigenvalue (which is doubly degenerate) reads
$\Lambda_2(m) = \rho_1(m) + \rho_2(m)$ 
and corresponds to the eigenfunction 
$x \mapsto \varphi_1(x_1) \varphi_2(x_2)$
or $x \mapsto \varphi_2(x_1) \varphi_1(x_2)$
(or any linear combination of these).
Its variational characterisation reads
\begin{equation}\label{eq:lambda2Q-var}
\Lambda_2(m) =
\inf_{\stackrel[\langle\phi_1,\phi\rangle=0]
{}
{\phi\in W^{1,2}(\Omega_0)\setminus\{0\}}
}
\frac{\|\nabla\phi\|^2
+m \, \|\gamma\phi\|^2}
{\|\phi\|^2} \,,
\end{equation}
where the norm~$\|\cdot\|$ is that of $L^2(\Omega_0)$,
$\langle\cdot,\cdot\rangle$ denotes the corresponding inner product
and  $\gamma: W^{1,2}(\Omega_0) \to L^2(\partial\Omega_0)$
stands for the trace operator. 
The variational characterisation~\eqref{Rayleigh} implies
$q_0[u] \geq E_0(m) \, \|u\|^2$ for every $u \in \mathcal{D}$.
For a particular subspace of~$\mathcal{D}$,
an explicit lower bound in terms of~\eqref{R-square} follows.

\begin{lemma}\label{lem:second-sector}
Let $m \geq 0$.
For every $u\in\mathcal{D}_{(-1)}\oplus\mathcal{D}_{(-i)}$,
\begin{equation*}
  q_0[u] \geq \Lambda_2(m) \, \|u\|^2.
\end{equation*}
\end{lemma}
\begin{proof}
Let us write
$u=u_{(-1)}+u_{(-i)}$ with $u_{(-1)} \in \mathcal{D}_{(-1)}$ 
and $u_{(-i)}\in \mathcal{D}_{(-i)}$. 

The definition of~$R$ yields
\begin{equation}\label{eq:component-characters}
\begin{aligned}
 u_{(-1)1}(-x_2,x_1)& = i u_{(-1)1}(x_1,x_2) \,,
 &
 u_{(-i)1}(-x_2,x_1)&=-u_{(-i)1}(x_1,x_2) \,,
 \\
 u_{(-1)2}(-x_2,x_1)&=-u_{(-1)2}(x_1,x_2) \,,
 &
 u_{(-i)2}(-x_2,x_1)&=-i u_{(-i)2}(x_1,x_2) \,.
\end{aligned}
\end{equation}
The first eigenfunction~$\phi_1$ of~\eqref{R-square} 
is invariant under the quarter-turn, \ie,
$\phi_1(-x_2,x_1)=\phi_1(x_1,x_2)$. 
Each component in~\eqref{eq:component-characters}, 
on the other hand, is multiplied by a
character different from $1$. 
The change of variables $(x_1,x_2)\mapsto(-x_2,x_1)$ therefore gives
\begin{equation*}
\big\langle \phi_1,u_{(\alpha)j} \big\rangle=0 
\end{equation*}
for each $\alpha \in \{-1,-i\}$ and $j \in \{1,2\}$.
Thus every non-zero scalar component $u_{(\alpha)j}$ 
is an admissible trial function in~\eqref{eq:lambda2Q-var}. 
Summing the resulting four inequalities 
and using the orthogonality of Lemma~\ref{lem:rotation},
we obtain the desired estimate
(which trivially holds also 
for possibly zero components $u_{(\alpha)j}$).
\end{proof}

Finally, we establish monotonicity properties of the Robin eigenvalues.
\begin{lemma}\label{lem:monotonicity}
Let $m \geq 0$.
The functions $s \mapsto \nu(s)^2$,
$m \mapsto \rho_1(m)$ and $m \mapsto \rho_2(m)$
are increasing and concave on $[0,\infty)$. 
Given any $c\geq1$, one has  
\begin{equation}\label{eq:delta-compare}
  4 \, \nu(\mbox{$\frac{m}{2c}$})^2
  \leq \rho_2(m) \leq 
  4 \, c^2 \, \nu(\mbox{$\frac{m}{2c}$})^2
  \,.
\end{equation}
\end{lemma}
\begin{proof}
In view of~\eqref{eq:lambda2I}, 
the monotonicity and concavity of~$\nu^2$ 
are equivalent to the monotonicity and concavity of~$\rho_2$.
The monotonicity and concavity of~$\rho_1$ and~$\rho_2$ 
follow from analysing 
the implicit equations~\eqref{implicit-RR1} and~\eqref{implicit-RR2},
respectively.
We prove the properties for~$\rho_1$.
The argument for~$\rho_2$ is similar (in fact, easier).

Set $F(r) := r\tan(\frac{r}{2})$. 
By~\eqref{implicit-RR1}, $\rho_1(m) = r(m)^2$,
where $r(m) \in [0,\pi)$ solves $F(r(m)) = m$.
Note that $r(m)=0$ if and only if $m=0$.
Since, for every $r \in (0,\pi)$,
\begin{equation*}
F'(r) = \tan(\mbox{$\frac{r}{2}$})
+  \frac{ \mbox{$\frac{r}{2}$}  } { \cos^2(\mbox{$\frac{r}{2}$}) } >0,
\qquad
F''(r) =
\frac{1} { \cos^2(\mbox{$\frac{r}{2}$}) } 
+ \frac{ \mbox{$\frac{r}{2}$} \sin(\mbox{$\frac{r}{2}$})  } 
{ \cos^3(\mbox{$\frac{r}{2}$}) } > 0
  \,, 
\end{equation*}
the implicit function theorem yields 
\begin{equation*}
r'(m)=\frac1{F'(r)} > 0 \,,\qquad
r''(m)=-\frac{F''(r)}{F'(r)^3} < 0 \,.
\end{equation*}
Hence, $m \mapsto r(m)$ is increasing and concave on $(0,\infty)$.
Moreover, 
$\rho_1'(m)=2 \, r(m) \, r'(m)>0$ 
and
\begin{equation*}
  \rho_1''(m)
  = \frac{2}{F'(r)^3}\bigl(F'(r)-rF''(r)\bigr)
  =  
  \frac{ 2 } {F'(r)^3 \, \cos^2(\mbox{$\frac{r}{2}$}) }
  \left[\sin(\mbox{$\frac{r}{2}$})\cos(\mbox{$\frac{r}{2}$})
  -\mbox{$\frac{r}{2}$}
  - \mbox{$\frac{r^2}{2}$}
  \tan(\mbox{$\frac{r}{2}$})\right]<0
\end{equation*}
for every $r \in (0,\pi)$, 
because $\sin(\frac{r}{2})\cos(\frac{r}{2})\leq \frac{r}{2}$ and
$\tan(\frac{r}{2})>0$.
Hence, $m \mapsto \rho_1(m)$ is increasing and concave on $(0,\infty)$.
These properties extend to $[0,\infty)$
by continuity at $m=0$
(it follows elementarily from
the variational characterisation of $\rho_1(m)$).

The lower bound of~\eqref{eq:delta-compare} 
follows at once by~\eqref{eq:lambda2I} and the monotonicity of~$\nu^2$.
For the upper bound, 
the relationship~\eqref{eq:lambda2I} and the concavity yield
$$
  4 \, \nu(\mbox{$\frac{m}{2c}$})^2
  = \rho_2(\mbox{$\frac{m}{c}$})
  = \rho_2\big( \mbox{$\frac{1}{c}$} m + (1-\mbox{$\frac{1}{c}$})0 \big)
  \geq \mbox{$\frac{1}{c}$} \, \rho_2(m) 
  + (1-\mbox{$\frac{1}{c}$}) \, \rho_2(0)
  \geq \mbox{$\frac{1}{c}$} \, \rho_2(m)
  \,.
$$
As $c\geq1$, the upper bound follows.
\end{proof}

\section{A sufficient condition}\label{Sec.sufficient}
In this section we derive a sufficient condition 
for the optimality of the square among all rectangles
under the area constraint.
Remarkably, it is expressed through the validity 
of an \emph{upper} bound to the eigenvalue in the \emph{square}.  
The result represents the cornerstone of our proof 
of Theorem~\ref{thm:main}.

The upper bound is expressed through the function 
$E:[0,\infty)\times(0,\infty) \to \R$ defined by
\begin{equation}\label{eq:H}
  E(\varrho_1,\varrho_2) := 
  \frac{\sqrt{\varrho_1^2+4\varrho_1\varrho_2+2\varrho_2^2}-\varrho_1}{2}
  \,.
\end{equation}
Note that, for every $\varrho_1 \geq 0$ and $\varrho_2>0$,
\begin{equation}\label{eq:H-range}
  \frac{\varrho_2}{2} 
  < E(\varrho_1,\varrho_2) < 
  \varrho_2 \,.
\end{equation}
Here the upper (respectively, lower) bound follows 
by comparing the radicand with $(\varrho_1+2\varrho_2)^2$
(respectively, with $(\varrho_1+\varrho_2)^2$).
(A better lower bound is given by~\eqref{improved} below.)
Recalling the definition of the eigenvalues 
of the Robin problem~\eqref{Robin-Robin},
we are now in a position to state the criterion.

\begin{proposition}\label{prop:criterion}
Let $m \geq 0$.
If $E_0(m) < E\big(\rho_1(m),\rho_2(m)\big)$, then
\begin{equation}\label{eq:strict-comparison}
E_t(m)>E_0(m)\qquad\text{for every }t\neq0 \,.
\end{equation}
\end{proposition}
\begin{proof}
Throughout the proof, we suppress the argument~$m$ 
in $E_t,\rho_1,\rho_2$ and $\Lambda_2 = \rho_1+\rho_2$.  
It is straightforward to check that 
the hypothesis is equivalent to
\begin{equation}\label{eq:threshold-algebra}
E_0(E_0+\Lambda_2) < \rho_2 (E_0+\Lambda_2-\demi\rho_2)
\,.
\end{equation}
From the upper bound of~\eqref{eq:H-range}, 
we also deduce that the hypothesis implies
$E_0 < \rho_2 \leq \Lambda_2$.

As already remarked above, it is enough to consider $t>0$.
Then we define
\begin{equation}\label{eq:hyperbolic}
c_t := \cosh(t)>1,\qquad C_t^+ :=\cosh(2t)=2c_t^2-1,\qquad
C_t^-:=\sinh(2t)>0, \qquad k_t :=\frac{m}{2c_t}. 
\end{equation}
Introducing, for every $u \in \mathcal{D}$,
\begin{equation*}
  a^\pm[u] :=  
  \pm (\|\partial_1 u\|^2 \pm \|\partial_2 u\|^2)
  \,, \qquad
  b^\pm[u] :=  
  \pm (\|\gamma_\parallel u\|^2 \pm \|\gamma_= u\|^2)
  \,,
\end{equation*}
the decomposition~\eqref{decomposition} is equivalent to 
$
  q_t = C_t^+ a^+ + m \, c_t \, b^+ + C_t^- a^-+ m \sinh(t) \, b^-
  \,.
$
Introducing $p_t^\pm := a^\pm + k_t \, b^\pm$,
we now use the alternative decomposition
\begin{equation}\label{eq:identities}
  q_t = C_t^+ p_t^+ + C_t^- p_t^- + k_t \, b^+ 
  \,,
\end{equation}
whose derivation employs the identities
$k_t \, (C_t^+ + 1) = m \, \cosh(t)$ 
and $k_t \, C_t^- = m \, \sinh(t)$.
Lemma~\ref{lem:direction} implies
\begin{equation}\label{eq:PZpositive}
\begin{aligned}
\demi \, (p_t^++p_t^-)[u]
&=\|\partial_2u\|^2
+k_t \, \|\gamma_{=}u\|^2
\geq\nu(k_t)^2 \,\|u\|^2,\\
\demi \, (p_t^+-p_t^-)[u]
&=\|\partial_1u\|^2
+k_t \, \|\gamma_{\parallel}u\|^2
\geq\nu(k_t)^2 \, \|u\|^2.
\end{aligned}
\end{equation}

By Lemma~\ref{lem:rotation}, it suffices to work separately in each pair
$\mathcal{D}_{(\alpha)} \oplus \mathcal{D}_{(-\alpha)}$, 
where $\alpha \in\{1,i\}$.
Fix such an~$\alpha$ and write $u=v+w$ 
with $v \in \mathcal{D}_{(\alpha)}$ and
$w \in \mathcal{D}_{(-\alpha)}$.
By the quarter-turn symmetry,
in analogy with the discussion below~\eqref{rotation},
$p_t^+$~is diagonal on the pair 
(meaning that $p_t^+(v,w) = 0$),
while $p_t^-$~is off-diagonal on the pair 
(meaning that $p_t^-(v,v) = 0 = p_t^-(w,w)$).
Define the scalars
\begin{equation*}
p_v := p_t^+[v]-2\,\nu(k_t)^2 \, \|v\|^2 \,,\qquad
p_w := p_t^+[w]-2\,\nu(k_t)^2 \, \|w\|^2 \,,
\end{equation*}
which are non-negative due to~\eqref{eq:PZpositive}.
What is more, the form 
$$
  (v,w) \mapsto
  p_t^+(v,w) + p_t^-(v,w) - 2\,\nu(k_t)^2 \, \langle v,w \rangle
  \ \cong \
  \begin{pmatrix}
    p_v & p_t^-(v,w)  \\
    p_t^-(w,v) & p_w \\
  \end{pmatrix}
$$
is non-negative by the same inequalities~\eqref{eq:PZpositive}. 
The Schwarz inequality for this form yields 
\begin{equation}\label{eq:cross}
|p_t^-(v,w)|^2\leq p_v \, p_w \,.
\end{equation}

To proceed further, we distinguish two cases.

\medskip
\noindent
\textbf{Case 1:} \fbox{$C_t^+ \, 2 \, \nu(k_t)^2 \geq E_0$}
\smallskip \\
By \eqref{eq:identities} and \eqref{eq:cross}, we have
\begin{equation}\label{eq:case1}
\begin{aligned}
q_{t}[u]-E_0 \, \|u\|^2
&\geq C_t^+ \, (p_v+p_w) - 2 \, C_t^- \sqrt{p_v \, p_w}
+k_t \, b^+[u] + \big(C_t^+ \, 2 \, \nu(k_t)^2-E_0\big) \, \|u\|^2 
\\
&\geq (C_t^+-C_t^-)(p_v+p_w) 
+k_t \, b^+[u] + \big(C_t^+ \, 2 \, \nu(k_t)^2-E_0\big) \, \|u\|^2 
\geq 0 
\,, 
\end{aligned}
\end{equation}
where the second estimate follows by
the arithmetic-geometric inequality $2\sqrt{p_vp_w}\leq p_v+p_w$.
Note that $C_t^+-C_t^-=e^{-2t}$ is positive.
It remains to show that $q_{t}[u]-E_0 \, \|u\|^2 > 0$
whenever~$u$ is non-zero,
because the infimum in~\eqref{Rayleigh} is attained.
Suppose that equality holds 
in the last inequality of~\eqref{eq:case1}.
Then $p_v=0=p_w$, $k_t \, b^+[u] = 0$ 
and $C_t^+ \, 2 \, \nu(k_t)^2 = E_0$.
It follows from~\eqref{eq:identities} that 
$
  q_0[u] 
  = p_t^+[u] + (2c_t-1) \, k_t \, b^+[u]
  = 2 \, \nu(k_t)^2 \, \|u\|^2
$.
However, this contradicts 
$q_0[u] \geq E_0 \, \|u\|^2 = C_t^+ \, 2 \, \nu(k_t)^2\|u\|^2$ 
because $C_t^+ > 1$.

\medskip
\noindent
\textbf{Case 2:} \fbox{$C_t^+ \, 2 \, \nu(k_t)^2 < E_0$}
\smallskip \\
For $\Lambda \in\{E_0,\Lambda_2\}$, we define
\begin{equation}\label{eq:ag}
\alpha_\Lambda=\frac{C_t^+ \, \Lambda - E_0}{\Lambda-2\,\nu(k_t)^2}
> 0
\,.
\end{equation}
The positivity is a consequence of a simultaneous 
positivity of the numerator and denominator. 
For $\Lambda = E_0$, it is clear from $C_t^+ > 1$
and the hypothesis of Case~2.
For $\Lambda = \Lambda_2$, it follows from 
the hypothesis of the proposition and~\eqref{eq:H-range},
which give $E_0 < \rho_2 \leq \Lambda_2$ for the numerator,
and from the first inequality of Lemma~\ref{lem:monotonicity}
for the denominator.
Thus $\alpha_\Lambda>0$ for both choices of~$\Lambda$.
It is straightforward to verify the identity 
\begin{equation}\label{eq:diagonal-identity}
\begin{aligned}
\lefteqn{
C_t^+ p_t^+[u] + k_t \, b^+[u] - E_0 \, \|u\|^2
- \alpha_\Lambda \, \left(p_t^+[u]-2 \, \nu(k_t)^2 \, \|u\|^2\right)
}
\\
&=(C_t^+-\alpha_\Lambda) \left(q_{0}[u]-\Lambda \, \|u\|^2\right)
+k_t \left[1-(C_t^+ - \alpha_\Lambda)
(2c_t-1)\right] b^+[u]
\end{aligned}
\end{equation}
valid for every $u \in \mathcal{D}$.

We claim that the right-hand side of~\eqref{eq:diagonal-identity}
is non-negative whenever $q_{0}[u] \geq \Lambda\, \|u\|^2$. 
For the first term, it follows from
\begin{equation*}
C_t^+ - \alpha_\Lambda
=\frac{E_0-C_t^+ \, 2\, \nu(k_t)^2}{\Lambda-2\, \nu(k_t)^2}>0.
\end{equation*}
Furthermore, using that $E_0 < \Lambda_2$,
this quantity is largest when $\Lambda=E_0$.
Using the last observation in the second term, we get 
$$
  1-(C_t^+ - \alpha_\Lambda) (2c_t-1)
  \geq \frac{2\,(c_t-1)
  \left[  
  - E_0 + 2\,\nu(k_t)^2\,c_t \, (2\,c_t+1)
  \right]
  }
  {E_0-2\, \nu(k_t)^2}
  > 0
  \,.
$$
We have already noticed that the denominator is positive,
while the positivity of the numerator follows from 
$E_0 < \rho_2$
and
$
  2\,\nu(k_t)^2\,c_t \, (2\,c_t+1)
  > 4\,c_t^2\,\nu(k_t)^2 
  \geq \rho_2
$
due to the second inequality of Lemma~\ref{lem:monotonicity}.
In summary, the left-hand side of~\eqref{eq:diagonal-identity}
is non-negative whenever $q_{0}[u] \geq \Lambda\, \|u\|^2$. 

We apply this observation to two realisations:
(a) $u := v$ and $\Lambda:=E_0$;
(b) $u := w$ and $\Lambda:=\Lambda_2$.
The validity of $q_{0}[u] \geq \Lambda\, \|u\|^2$ 
follows from the variational characterisation of~$E_0$ 
and Lemma~\ref{lem:second-sector}, respectively.
Recalling~\eqref{eq:identities} and~\eqref{eq:cross},
we thus obtain
\begin{equation}\label{eq:schurform}
  q_t[u] - E_0 \, \|u\|^2
  \geq \alpha_{E_0} \, p_v + \alpha_{\Lambda_2} \, p_w
  - 2 \, C_t^- \sqrt{p_v \, p_w}
  = \big(\sqrt{p_v},\sqrt{p_w}\big) 
  \begin{pmatrix}
    \alpha_{E_0} & -C_t^- \\
    -C_t^- & \alpha_{\Lambda_2}
  \end{pmatrix}
  \begin{pmatrix}
  \sqrt{p_v} \\ \sqrt{p_w}
  \end{pmatrix}
\end{equation}
for every $u = v + w$ with $v \in \mathcal{D}_{(\alpha)}$ and
$w \in \mathcal{D}_{(-\alpha)}$.
The right-hand side is non-negative
if and only if the eigenvalues of the matrix are non-negative. 
They are actually positive.
Indeed, since the trace is positive, 
it is enough to verify the positivity of the determinant
\begin{equation*}
\begin{aligned}
  \alpha_{E_0} \alpha_{\Lambda_2} - (C_t^-)^2
  = \frac{(C_t^+-1) \, \bigl[(C_t^++1) \, 2 \, \nu(k_t)^2 \,
  \big(E_0+\Lambda_2-2 \, \nu(k_t)^2\big)
  -E_0 \, (E_0+\Lambda_2) \bigr]}
  {\big(E_0- 2 \, \nu(k_t)^2\big)
  \big(\Lambda_2- 2 \, \nu(k_t)^2\big)}
  > 0
  \,.
\end{aligned}
\end{equation*}
We have already noticed that the denominator is positive,
while the positivity of the numerator follows 
by~\eqref{eq:threshold-algebra} and Lemma~\ref{lem:monotonicity}.

It remains to show the strict inequality
$q_{t}[u]-E_0 \, \|u\|^2 > 0$ whenever~$u$ is non-zero.
Suppose that the left-hand side of~\eqref{eq:schurform} 
equals zero. 
The positive definiteness forces $p_v=0=p_w$.
Recalling that the right-hand side of~\eqref{eq:diagonal-identity}
is non-negative for the choices~(a) and~(b) above,
it follows that 
$$
  \tilde{q}_t[v] :=
  C_t^+ p_t^+[v] + k_t \, b^+[v] - E_0 \, \|v\|^2 \geq 0
  \qquad \mbox{and} \qquad
  \tilde{q}_t[w] :=
  C_t^+ p_t^+[w] + k_t \, b^+[w] - E_0 \, \|w\|^2 \geq 0
  \,.
$$
However, using the diagonality of~$p_t^+$ and~$b^+$,
the off-diagonality of~$p_t^-$ together with~\eqref{eq:cross}
and the orthogonality $\langle v,w\rangle = 0$, one has
$$
  0 = q_{t}[u]-E_0 \, \|u\|^2
  = \tilde{q}_t[v] + \tilde{q}_t[w] 
  \,,
$$ 
which forces each of these non-negative 
terms~$\tilde{q}_t[v]$ and~$\tilde{q}_t[w]$ to vanish.
Consequently, the right-hand side of~\eqref{eq:diagonal-identity}
equals zero for the choices~(a) and~(b) 
(because its left-hand side equals zero).
Since $q_{0}[u] \geq \Lambda\, \|u\|^2$ for these choices,
it follows that $k_t \, b^+[v] = 0 = k_t \, b^+[w]$.
In summary, $k_t \, b^+[u] = 0$ for $u=v+w$.
Consequently, $q_0[u] = 2 \, \nu(k_t)^2 \, \|u\|^2$.
However, this contradicts $q_0[u] \geq E_0 \, \|u\|^2$ 
because of the hypothesis of Case~2.
\end{proof}

\section{A scalar upper-bound criterion}\label{Sec.scalar}
By Proposition~\ref{prop:criterion},
the optimality of the square under the area constraint
has been reduced to deriving a suitable upper bound 
to~$E_0(m)$ for the square. 
This is done in this section.

Because of the variational characterisation~\eqref{Rayleigh},
everything reduces to finding a suitable trial function
for the square. 
However, the infinite-mass boundary conditions 
make this methodologically simple idea non-trivial.
First of all, we therefore bypass the unpleasant boundary conditions
by establishing an alternative trial argument
for scalar functions, subject to no boundary conditions. 

\begin{proposition}\label{lem:scalar-trial}
Let $m\geq0$. If $\Lambda>0$ and $\phi\in W^{1,2}(\Omega_0)$ obey
\begin{equation}\label{eq:scalar-trial-condition}
\|(\partial_1 + i \partial_2)\phi\|^2
+\left(m+\mbox{$\sqrt{m^2+\Lambda}$}\right)\|\gamma\phi\|^2
< \Lambda \, \|\phi\|^2
  \,,
\end{equation}
then $E_0(m) < \Lambda$.
\end{proposition}
\begin{proof}
Let $q[\phi]$ denote the left-hand side 
of~\eqref{eq:scalar-trial-condition}
and denote $\lambda:=\sqrt{m^2+\Lambda}$ and $\alpha := m+\lambda$.
In this proof, we also set $H_m := H_{1,1} = \hat{H}_{1,1}$,
to stress the dependence of the Dirac operator on the mass~$m$.
Recalling that $\sigma(H_m) \subset (-\infty,-m)\cup(m,\infty)$,
it follows that $H_{\frac{\alpha}{2}} - \frac{\alpha}{2}$ 
is boundedly invertible.
Consequently, the spinor
$$
  u := (H_{\frac{\alpha}{2}} - \mbox{$\frac{\alpha}{2}$})^{-1}
  \begin{pmatrix}
    \phi \\ 0
  \end{pmatrix}
  \in \mathcal{D}
$$
is well defined. 
Its components satisfy 
$-i(\partial_1 - i \partial_2) u_2 = \phi$
and $-i(\partial_1 + i \partial_2) u_1 = \alpha u_2$.

For any $\psi \in W^{1,2}(\Omega_0)$,
an integration by parts yields
\begin{equation*}
  \langle \psi,\phi\rangle 
  = \alpha^{-1} \langle (\partial_1 + i \partial_2) \psi, 
  (\partial_1 + i \partial_2)u_1\rangle
  + \langle \gamma\psi,\gamma u_1\rangle 
  \,.
\end{equation*}
Thus $q(\psi,u_1) = \alpha \, \langle \psi,\phi\rangle$.
Let us use this identity for $\psi:=\phi$ and then for $\psi := u_1$.
Applying the Schwarz inequality first to the (non-negative) form~$q$ 
and then in $L^2(\Omega_0)$, we obtain
$$
  \alpha^2 \, \|\phi\|^4
  = |q(\phi,u_1)|^2
  \leq q[\phi] \, q[u_1]
  = \alpha \, q[\phi] \, \langle u_1,\phi\rangle
  \leq \alpha \, q[\phi] \, \|u_1\| \, \|\phi\|
  \,.
$$
In particular, it follows that $\langle u_1,\phi\rangle$
is real and non-negative.
By the hypothesis~\eqref{eq:scalar-trial-condition} 
(which particularly implies that~$\phi$ is non-zero)
and by the elementary relationship $\Lambda/\alpha = \lambda-m$,
it follows that  
$\|\phi\| < (\lambda-m) \, \|u_1\|$.
Consequently,
$$
  \|\phi + m u_1 \| \leq \|\phi\| + m \, \|u_1\|
  < \lambda \, \|u_1\|
  \,.
$$
It follows that
$$
  \| H_m u \| =
  \left\|
  \begin{pmatrix}
    \phi + m u_1 
    \\
    \lambda \, u_2
  \end{pmatrix}
  \right\|
  < \lambda \, \|u\|
  \,.
$$
By the variational characterisation of~$E_0(m)$ 
(determined by~\eqref{Rayleigh}),
it follows that $E_0(m) + m^2 < \lambda^2$,
which is equivalent to the desired inequality. 
\end{proof}

Now we turn to the question how to choose 
the trial function~$\phi$ in Proposition~\ref{lem:scalar-trial}.
To make the integrations appearing in~\eqref{eq:scalar-trial-condition}
simple, we restrict to polynomials of low degree. 
By symmetry of the square~$\Omega_0$, 
it is natural to further restrict to polynomials
which are invariant under the quarter-turn.
It turns out that the quartic polynomial 
\begin{equation}\label{eq:quartic-trial-function}
\phi(x_1,x_2) :=
12-20(x_1^2+x_2^2)+16 (x_1^2-x_2^2) (x_1^2-x_2^2+4 i x_1 x_2)
+4m(1-4x_1^2)(1-4x_2^2)
\end{equation}
is the lowest-degree polynomial doing the job for every~$m$.
Note that both its real and imaginary parts 
are invariant under the quarter-turn. 
The imaginary term is $16 i \Im[(x + iy)^4]$, 
which changes sign under reflection across an axis; 
it contributes to  
$\|(\partial_1 + i \partial_2)\phi\|^2$
in~\eqref{eq:scalar-trial-condition}
and leads to derivative cancellations.
The term proportional to~$m$ vanishes on all edges, 
allowing the bulk profile to change with~$m$, 
while the boundary norm stays fixed.
Using~\eqref{eq:quartic-trial-function},
we arrive at the following explicit bound.

\begin{lemma}\label{lem:quartic-upper}
For every $m\geq0$, one has
\begin{equation*}
E_0(m) < \Lambda(m) := \frac{236m^2+790m+786}{9m^2+71m+113} \,.
\end{equation*}
\end{lemma}
\begin{proof}
After tedious but straightforward computations, 
one gets
\begin{equation*} 
\begin{aligned}
\|\phi\|^2 
&=\frac{4(1792m^2+14128m+32533)}{1575} 
&&> \frac{9m^2+71m+165}{2}
\,,
\\
\|(\partial_1 + i \partial_2)\phi\|^2
&=\frac{32(128m^2+336m+223)}{45} 
&&<  92m^2+239m+159
\,,
\\ 
\|\gamma\phi\|^2 &= \frac{49136}{315} 
&&< 156 
\,.
\end{aligned}
\end{equation*}
Here the inequalities are just to simplify the inhuman numbers
before applying Proposition~\ref{lem:scalar-trial}.
Moreover, we use the elementary inequality
$
  6\sqrt{m^2+\Lambda}\leq m^2+\Lambda+9
$,
which follows from $(\sqrt{m^2+\Lambda}-3)^2\geq 0$.
Putting the estimates into~\eqref{eq:scalar-trial-condition},
we arrive at the announced bound.
\end{proof}

Lemma~\ref{Lem.Poincare}
yields the following very human estimate
on the bound from the previous lemma.
\begin{lemma}\label{lem:quartic-comparison}
For every $m\geq0$,
\begin{equation*}
\Lambda(m) < 2\sqrt2\,\nu(\mbox{$\frac{m}{2}$})^2 \,.
\end{equation*}
\end{lemma}
\begin{proof}
Introduce the rational function
\begin{equation}\label{eq:quartic-L}
L(m):=\frac{251m+467}{9m+67}.
\end{equation}
Using
\begin{equation*}
\begin{aligned}
(251m+467)(9m^2+71m+113)&-(9m+67)(236m^2+790m+786)\\
&=15m(3m-10)^2+2m^2+16m+109>0 \,,
\end{aligned}
\end{equation*}
we obtain an intermediate bound $\Lambda(m) < L(m)$.
By Lemma~\ref{Lem.Poincare}, it remains to prove the inequality
$$
  L(m) < \frac{\pi^2}{\sqrt{2}} \,
  \frac{16m+3\pi^2}{4m+3\pi^2}
  =: K(m)
  \,.
$$
The endpoint values are
\begin{equation*}
\begin{aligned}
L(0)&=\frac{467}{67},
&& \lim_{m\to\infty}L(m)&=\frac{251}{9},
\\
K(0)&=\frac{\pi^2}{\sqrt2},
&& \lim_{m\to\infty} K(m) &=\frac{4\pi^2}{\sqrt2}.
\end{aligned}
\end{equation*}
Moreover, the two functions admit the interpolation representations
\begin{equation*}
\begin{aligned}
L(m)&=\frac{467}{67} \, (1-l(m))
+\frac{251}{9} \, l(m) \,, 
&&&
l(m) &:= \frac{9m}{9m+67}  \,,
\\
K(m)&=
\frac{\pi^2}{\sqrt2}\, (1-k(m))
+\frac{4\pi^2}{\sqrt2} \, k(m) \,,
&&&
k(m) &:= \frac{4m}{4m+3\pi^2} \,.
\end{aligned}
\end{equation*}
The elementary rational bounds
\begin{equation*}
3.141<\pi<\frac{22}{7}
\qquad\mbox{and}\qquad 
\sqrt2<1.415
\end{equation*}
show that
\begin{equation*}
\begin{aligned}
\frac{\pi^2}{\sqrt2}-\frac{467}{67}
&>\frac{3.141^2}{1.415}-\frac{467}{67}
=\frac{209027}{94805000}>0,\\
\frac{4\pi^2}{\sqrt2}-\frac{251}{9}
&>\frac{4\cdot3.141^2}{1.415}-\frac{251}{9}
=\frac{1679}{3183750}>0.
\end{aligned}
\end{equation*}
Moreover,
\begin{equation*}
\frac{3\pi^2}{4}
<\frac{3}{4}\left(\frac{22}{7}\right)^2
=\frac{363}{49}<\frac{67}{9},
\qquad\mbox{because}\qquad
 \frac{67}{9}-\frac{363}{49}=\frac{16}{441}>0
 \,.
\end{equation*}
It follows that $k(m) > l(m)$ for all $m>0$
and $k(0) = l(0)$.
The endpoint comparisons above then imply that  
$K(m)>L(m)$ for every $m\geq0$,
which concludes the proof of the lemma.
\end{proof}

\section{Proof of Theorem \ref{thm:main}}\label{Sec.proof}
\subsection{The isochoric constraint}
Lemmata~\ref{lem:quartic-upper} and~\ref{lem:quartic-comparison} imply 
\begin{equation*}
E_0(m) < 2\sqrt2\,\nu(\mbox{$\frac{m}{2}$})^2 
= \frac{\rho_2(m)}{\sqrt{2}}
\,.
\end{equation*}
To apply Proposition~\ref{prop:criterion},
it remains to show that the right-hand side is bounded from above by
$E(\rho_1(m),\rho_2(m))$.
The lower bound of~\eqref{eq:H-range} is not sufficient 
for this purpose.
However, the desired improved bound 
\begin{equation}\label{improved}
  E(\varrho_1,\varrho_2) \geq \frac{\varrho_2}{\sqrt{2}} 
\end{equation}
does hold; this can be checked by a direct squaring. 
In summary, 
$
  E_t(m) > E_0(m) 
$
for all $t \not= 0$ and $m \geq 0$.
This is equivalent to $\lambda_1(a_t,b_t) > \lambda_1(1,1)$ 
for all $t \not= 0$ and $m \geq 0$,
where~$a_t,b_t$ defined in~\eqref{parameterisation}
satisfy $a_t b_t = 1$.
In words, we have got the strict optimality
of the unit square among all unit-area rectangles. 

For an arbitrary area~$\tau^2$ with $\tau > 0$, 
formula~\eqref{hat} yields (for every $a,b>0$)
\begin{equation}\label{eq:scaling}
\lambda_1(\tau a,\tau b;m) 
= \tau^{-1} \lambda_1(a,b;\tau m) \,.
\end{equation}
So it is enough to apply the unit-area result for the mass~$\tau m$.
This proves the first inequality of Theorem \ref{thm:main}
as well as the uniqueness of the square for the equality case.

\subsection{The isoperimetric constraint}
Set
$$
  \tau := \frac{\mbox{$\sqrt{ab}$}}{\mbox{$\frac{a+b}{2}$}}
  \leq 1
  \,.
$$ 
with equality if and only if $a=b$.
Using~\eqref{eq:scaling}, one has
$$
  \lambda_1\big(\mbox{$\sqrt{ab},\sqrt{ab}$};m\big) 
  = \lambda_1\big(\tau\mbox{$\frac{a+b}{2},\tau\frac{a+b}{2}$};m\big) 
  = \tau^{-1} 
  \lambda_1\big(\mbox{$\frac{a+b}{2},\frac{a+b}{2}$};\tau m\big) 
  \geq \lambda_1\big(\mbox{$\frac{a+b}{2},\frac{a+b}{2}$};m\big) 
  \,,
$$
where the inequality follows by~\eqref{Rayleigh} and~\eqref{hat}.  
The inequality is an equality if and only if $a=b$.  
In fact, 
by~\eqref{Rayleigh} and Lemma~\ref{lem:direction},
it is possible to establish the quantitative lower bound
$$
  \lambda_1\big(\mbox{$\sqrt{ab},\sqrt{ab}$};m\big)^2  
  - \lambda_1\big(\mbox{$\frac{a+b}{2},\frac{a+b}{2}$};m\big)^2 
  \geq  
  2 \, \big(\tau^{-2}-1\big) \,
  \left(\frac{\pi}{a+b}\right)^2
  .
$$

\subsection*{AI usage disclosure}
AI tools were used for mathematical exploration and proofreading. AI-assisted arguments were checked and rewritten by the authors, 
who take responsibility for their correctness.

\section*{Acknowledgements}
D. Krej\v{c}i\v{r}\'{i}k and R. Sannipoli were supported 
by Czech Science Foundation no. 26-21940S.
R. Sannipoli has been partially supported by the GNAMPA group of INdAM. 

%
\bibliographystyle{amsplain}
\bibliography{references}

\end{document}